\documentclass[onefignum,onetabnum]{siamart251216}

\usepackage{lipsum}
\usepackage{amsfonts}
\usepackage{graphicx}
\usepackage{epstopdf}
\usepackage{algorithmic}
\ifpdf
  \DeclareGraphicsExtensions{.eps,.pdf,.png,.jpg}
\else
  \DeclareGraphicsExtensions{.eps}
\fi

\newsiamremark{remark}{Remark}
\newsiamremark{hypothesis}{Hypothesis}
\crefname{hypothesis}{Hypothesis}{Hypotheses}
\newsiamthm{claim}{Claim}
\newsiamremark{fact}{Fact}
\crefname{fact}{Fact}{Facts}

\headers{Algorithms for functions of positive definite matrices and pencils}{Dario A. Bini and Bruno Iannazzo}

\title{Algorithms for functions of positive definite matrices and definite pencils\thanks{
\funding{
}}}

\author{Dario A. Bini\thanks{Department of Mathematics, University of Pisa, Pisa, Italy  (\email{bini@dm.unipi.it}).}
\and Bruno Iannazzo\thanks{Department of Mathematics and Computer Science, Università degli Studi di Perugia, Perugia, Italy 
  (\email{bruno.iannazzo@unipg.it}.}
}

\usepackage{amsopn}
\DeclareMathOperator{\diag}{diag}

\ifpdf
\hypersetup{
  pdftitle={Algorithms for functions of positive definite matrices and definite pencils},
  pdfauthor={D. A. Bini and B. Iannazzo}
}
\fi

\usepackage{amsfonts,amsmath}
\usepackage{algorithm2e}
\usepackage{graphicx,color}
\usepackage{comment}
\DeclareMathOperator{\fl}{fl}
\DeclareMathOperator{\cond}{cond}

\newcommand{\wh}{\widehat}
\newcommand{\wt}{\widetilde}
\newcommand{\D}{\mathcal D}
\newcommand{\fab}[3]{#1(#2;#3)}

\title{Algorithms for functions of positive definite matrices and definite pencils}
\author{Dario A. Bini\thanks{Department of Mathematics, University of Pisa, Italy, ({\tt dario.bini@unipi.it}),}\and Bruno Iannazzo\thanks{Department of Mathematics and Computer Science, Università degli Studi di Perugia, Italy ({\tt bruno.iannazzo@unipg.it}).}}
\date{}

\begin{document}
\maketitle

\begin{abstract}
Primary matrix functions of a positive definite matrix $A$ are expressed using the singular value decomposition of the Cholesky factor of $A$. This idea also applies to functions of definite pencils of the form $Af(A^{-1}B)$, associated with a pair $(A,B)$ of positive definite matrices. Connections with the polar decomposition, generalized matrix functions, and the generalized singular value decomposition are discussed. Algorithms based on these expressions are designed and shown to be competitive with respect to the state of the art.
\end{abstract}

\begin{keywords}
positive definite matrix, definite matrix pencil, primary matrix functions, polar decomposition, generalized matrix functions, generalized singular value decomposition (GSVD)
\end{keywords}

\begin{MSCcodes}
15A16, 15B57, 65F60
\end{MSCcodes}

\section{Introduction}

The extension of a function $f:\mathbb R_+\rightarrow \mathbb R$ from positive numbers to Hermitian positive definite matrices $A\in\mathbb{C}^{n\times n}$ is customarily obtained by diagonalization. Since there exists a unitary matrix $U$ and a diagonal matrix $D=\operatorname{diag}(\lambda_1,\ldots,\lambda_n)$ with positive diagonal entries such that $A=UDU^*$, one defines
\begin{equation}\label{eq:1}
    f(A):=U\diag(f(\lambda_1),\ldots,f(\lambda_n))U^*.
\end{equation}

Notice that if the domain of $f$ is $\mathcal I\subset \mathbb R_+$, then \eqref{eq:1} yields a consistent definition for $f(A)$ whenever the eigenvalues of $A$ belong to $\mathcal I$. We say that $f(A)$ is the \emph{primary matrix function} stemming from the function $f$.

The definition is independent of the diagonalization and satisfies \emph{commutativity with similarities}; namely, if $M\in\mathbb{C}^{n\times n}$ is invertible, then $f(M^{-1}AM)=M^{-1}f(A)M$. Note also that $f(A)$ commutes with $A$. These properties can be found in the treatise \cite{1}, to which we refer the reader for further details and applications.

Definition \eqref{eq:1} immediately provides a rough but effective algorithm for computing $f(A)$:
\begin{itemize}
    \item[(i)] compute the Schur form / eigendecomposition $A=UDU^*$;
    \item[(ii)] apply formula \eqref{eq:1} to obtain $f(A)$.
\end{itemize}
This represents the state-of-the-art black-box algorithm for this problem, although in specific instances—such as the square root—tailored algorithms may be superior. For example, the principal square root of a positive definite matrix can be efficiently computed via fixed-point iterations, like Newton's method.
For the specific case of the matrix square root, the author's ``preferred iteration'' in \cite{1} consists of two steps:
\begin{itemize}
    \item[(i)] compute the Cholesky factorization $A=R^*R$;
    \item[(ii)] compute the polar decomposition of $R$, namely $R=QH$, using a fixed-point iteration, and output the square root $A^{1/2}=H$.
\end{itemize}

Recall that the polar decomposition of a given matrix $R$ is the pair $(Q ,H)$  where $Q$ and $H$ are a unitary and a Hermitian matrix, respectively, such that $R=QH$. This factorization is unique for an invertible matrix (such as the Cholesky factor of a positive definite matrix) and is related to the Singular Value Decomposition (SVD) of $R$. Namely, if $R=U\Sigma V^*$ is an SVD, then $Q=UV^*$ and $H=V\Sigma V^*$ \cite{1}.

In this paper, we generalize this approach and extend it to the computation of any primary matrix function $f(A)$ of a positive definite matrix $A$. More precisely, we establish a set of formulae connecting $f(A)$ with the singular value decomposition (SVD) and the polar decomposition of the factor $R$ from a full-rank factorization $A = R^*R$ (such as the Cholesky factorization), operating through the auxiliary function $\widehat{f}(z) = f(z^2)/z$.

Next, we extend these results to functions of definite pencils—that is, functions of two matrix variables defined by $\fab{f}{A}{B} := Af(A^{-1}B)$ associated with a definite pencil $B - \lambda A$, where $A$ and $B$ are positive definite. 
Such functions have been investigated from a computational viewpoint in \cite{7} and arise in numerous applications, including the definition of the matrix exponential and geodesics in the Riemannian geometry of positive definite matrices \cite{5.1}, the computation of matrix geometric means \cite{1.2}, and domain decomposition methods \cite{5.2} (see also the references in \cite{7}).
Moreover, we relate $f(A)$ to the generalized matrix function $\widehat{f}^\diamond(R) := U\widehat{f}(\Sigma)V^*$.

These theoretical results enable us to design novel algorithms for computing primary matrix functions $f(A)$ and functions of definite pencils $\fab{f}{A}{B}$.  We perform an error analysis showing that the newly proposed algorithms for $f(A)$ in finite-precision arithmetic have the same stability features as the one based on diagonalization, being mixed forward-backward stable. While the proposed algorithms have a higher computational cost with respect to the customary algorithms, numerical experiments demonstrate that in terms of accuracy they perform competitively with the standard diagonalization approach in the finite-precision arithmetic computation of $f(A)$, while for functions of a definite pencil they outperform the existing algorithms.

The remainder of this paper is organized as follows. Section \ref{sec:res} presents the theoretical results relating $f(A)$ and $\fab{f}{A}{B}$ to the SVD and polar decomposition of the factor $R$ in $A = R^*R$, as well as the connection between $f(A)$ and $\widehat{f}^\diamond(R)$. Section \ref{sec:algo} details the design of the algorithms derived from these theoretical foundations. Section \ref{sec:tests} reports and discusses the results of our numerical tests.  The appendix is devoted to the error analysis.

\section{Main results}\label{sec:res}
We start by providing expressions of $f(A)$ in terms of the SVD and of the polar decomposition of the factor $R$ in a general full-rank factorization $A=R^*R$.

\begin{theorem}\label{thm:1}
Let $A\in\mathbb C^{n\times n}$ be a Hermitian positive definite matrix and $A=R^*R$ be a full-rank factorization. Moreover, let $R=U\Sigma V^*$ and $R=QH$ be the SVD and the polar decomposition of $R$, respectively. Then we have
\begin{equation}\label{eq:2}
    f(A) = Vf(\Sigma^2)V^* = R^* U \wh f(\Sigma) V^*\ = f(H^2) = R^*Q\wh f(H),
\end{equation}
where $\wh f(z) = f(z^2)/z$.
\end{theorem}
\begin{proof}
From $R^*R=V\Sigma^2 V^*$ we get the first equality using commutativity with similarities of primary matrix functions. From $R^*=V\Sigma U^*$ we obtain $V=R^*U\Sigma^{-1}$ and
\begin{equation}\label{eq:3}
    Vf(\Sigma^2)V^*=R^*U\Sigma^{-1}f(\Sigma^2)V^*=R^*U\wh f(\Sigma)V^*.
\end{equation}
From $A=R^*R=HQ^*QH=H^2$ we get $f(A)=f(H^2)$ and using the right hand side of \eqref{eq:3} we get
\[
    f(A) = R^*UV^*V\wh f(\Sigma)V^* 
    = R^*Q\wh f(H),
\]
where we used $Q=UV^*$ and $H=V\Sigma V^*$.
\end{proof}

An interesting connection can be made with {\em generalized matrix functions} \cite{6}, which we would call {\em matrix pseudofunctions}, since they generalize the pseudoinverse and not the primary matrix functions. 

If $A\in\mathbb C^{n\times n}$ has SVD $A=U\Sigma V^*$, with $\Sigma = \diag(\sigma_1,\ldots,\sigma_n)$, such that $\sigma_\ell>\sigma_{\ell+1}=0$ (we define $\sigma_{n+1}:=0$) then the matrix pseudofunction stemming from $f$ is 
\[
    f^\diamond(A) 
    := U\diag(f(\sigma_1),\ldots,f(\sigma_\ell),0,\ldots,0)V^*.
\]

With this definition, if $A$ is positive definite with full-rank factorization $A=R^*R$, from \eqref{eq:2} we get the following simple formula that connects $f(A)$ and $\widehat f^\diamond(R)$.
\begin{equation}
    f(A) = R^*\wh f^\diamond(R).
\end{equation}

\bigskip

\subsection{Functions of definite pencils} A problem that we treat with similar techniques is the computation of the {\em function of a definite pencil}, that is a function of two matrix variables 
\begin{equation}\label{eq:fab}
\fab{f}{A}{B}:=Af(A^{-1}B)
\end{equation}
 associated with a definite pencil $B-\lambda A$, with $A$ and $B$ positive definite.
With abuse of notation, we denote with the same symbol $f(\cdot)$ the two different functions $f(A;B)$ and $f(X)$ related by \eqref{eq:fab} for $X=A^{-1}B$. The notation's ambiguity is clarified by the number of function variables.

Although the matrix $A^{-1}B$ appearing in the argument of $f$ may not be positive definite, by introducing $A^{1/2}$ and $A^{-1/2}$—which are the primary matrix functions stemming from $z^{1/2}$ and $z^{-1/2}$, respectively—one observes that
\[
    A^{-1}B = A^{-1/2}\bigl(A^{-1/2}BA^{-1/2}\bigr)A^{1/2},
\]
where we have used $(A^{1/2})^{-1}=A^{-1/2}$ and $(A^{-1/2})^2=A^{-1}$, which can be
readily established using the definition.
Thus, $A^{-1}B$ is similar to the positive definite matrix $A^{-1/2}BA^{-1/2}$, allowing us to define
\[
    Af(A^{-1}B) := A^{1/2}f\bigl(A^{-1/2}BA^{-1/2}\bigr)A^{1/2}.
\]

The class of functions of Hermitian-definite pencils—namely, $Af(A^{-1}B)$ where $B$ is Hermitian and not necessarily positive definite—has been considered from a computational viewpoint in \cite{7}.

The most reliable algorithm for the function $\fab{f}{A}{B}$, according to \cite{7}, is the Cholesky-Schur algorithm, that forms the Cholesky factorization $A=R^*R$, the Schur decomposition 
$R^{-*}BR^{-1}=U\diag(\lambda_1,\ldots,\lambda_n)U^*$, and then computes
\[
    Af(A^{-1}B) = R^*U\diag(f(\lambda_1),\ldots,f(\lambda_n))U^*R.
\]
(The notation $R^{-*}$ stands for $(R^{-1})^*=(R^*)^{-1}$.)

Nevertheless, with $f(z)=z^{1/2}$, the function $\fab{f}{A}{B}$ is the geometric mean of the two matrices $A$ and $B$, and in this case the idea of using the polar decomposition \cite{2} yields an algorithm that outperforms the Cholesky-Schur algorithm, and it is the best algorithm for this problem, according to \cite{4} and \cite{3}. 

In the next theorem, we provide the basis to extend this successful approach from the square root to all functions of definite pencils.

\begin{theorem}\label{thm:2}
Let $A,B\in\mathbb C^{n\times n}$ be Hermitian positive definite matrices with full-rank factorizations (e.g. Cholesky factorizations) $A=R_A^*R_A$, $B=R_B^*R_B$, respectively. Let 
$R_BR_A^{-1}=U\Sigma V^*$ and $R_BR_A^{-1}=QH$ be an SVD and the polar decomposition of $R_BR_A^{-1}$, respectively. We have
\begin{equation}\label{eq:5}
    \begin{split}
    Af(A^{-1}B) 
    & = R_A^*Vf(\Sigma^2)V^*R_A
    = R_B^*U\wh f(\Sigma)V^*R_A\\
    & = R_A^*f(H^2)R_A
    = R_B^*Q\wh f(H)R_A,
    \end{split}
\end{equation}
where $\wh f = f(z^2)/z$.
\end{theorem}
\begin{proof}
Using the commutativity of primary matrix functions with similarities, we obtain
\begin{equation}\nonumber
\begin{split}
    Af(A^{-1}B) & = 
    R_A^*R_Af(R_A^{-1}R_A^{-*}R_B^*R_B)
    = R_A^*f(R_A^{-*}R_B^*R_BR_A^{-1})R_A\\
    & = R_A^*f(V\Sigma^2V^*)R_A = R_A^*Vf(\Sigma^2)V^*R_A,
\end{split}
\end{equation}
and since $R_A=V\Sigma^{-1}U^*R_B$, we have
\[
    Af(A^{-1}B) = R_B^*U\Sigma^{-1}V^*Vf(\Sigma^2)V^*R_A= R_B^*U\wh f(\Sigma)V^*R_A.
\]
Using $H=V\Sigma V^*$ we obtain $Vf(\Sigma^2)V^*=f(H^2)$ and the third formula of \eqref{eq:5}, while for the last formula we have
\[
    R_B^*U\wh f(\Sigma)V^*R_A = R_B^*UV^*V\wh f(\Sigma)V^*R_A = R_B^*Q\wh f(H)R_A,
\]
where we used $Q=UV^*$ and $H=V\Sigma V^*$.
\end{proof}

A matrix pseudofunction formulation of functions of definite pencils can be given using \eqref{eq:5}, namely
\begin{equation}
    Af(A^{-1}B) = R_B^*\wh f^\diamond(R_BR_A^{-1})R_A.
\end{equation}

Another interesting connection is with the Generalized Singular Value Decomposition (GSVD) that is defined for an arbitrary pair of (possibly rectangular) matrices \cite{8.1,8.2}, and for the pair $(R_A,R_B)$ of invertible matrices has the form
\[
    R_A = P_A\Sigma_A R,
    \qquad
    R_B = P_B\Sigma_B R,
\]
where $P_A,P_B$ are unitary, $R$ is invertible, while $\Sigma_A$ and $\Sigma_B$ are diagonal matrices with positive diagonal such that $\Sigma_A^2+\Sigma_B^2=I$.

From
\[
    R_BR_A^{-1} = P_B\Sigma_BRR^{-1}\Sigma_A^{-1}P_A^*
    =P_B\Sigma_B\Sigma_A^{-1}P_A^*,
\]
we obtain the formula
\begin{equation}\label{eq:7}
    \begin{split}
    Af(A^{-1}B)
    & = R_A^*f((R_BR_A^{-1})^*R_BR_A^{-1})R_A\\
    & = R^*\Sigma_AP_A^*f(P_A\Sigma_A^{-1}\Sigma_BP_B^*P_B\Sigma_B\Sigma_A^{-1}P_A^*)P_A\Sigma_AR\\
    & = R^*\Sigma_Af(\Sigma_A^{-2}\Sigma_B^2)\Sigma_AR\, .
    \end{split}
\end{equation}

From a slightly different perspective, formula \eqref{eq:7} can be obtained by applying to $f(A;B)$ the congruence with $R^{-1}$ that yields $R^{-*}f(A;B)R^{-1}=f(\Sigma_A^2;\Sigma_B^2)=f(\Sigma_A^2;I-\Sigma_A^2)$, where we have used the property that $\Sigma_A$, $\Sigma_B$ and $f(\Sigma_A^{-2}\Sigma_B^2)$ commute since they are diagonal matrices.

From a computational point of view, it is useful noting that the matrices $A$ and $B$ can be swapped using the function $g(x):=xf(1/x)$. In fact, we have
\[
    \fab{f}{A}{B} = Af(A^{-1}B) = B(B^{-1}A)f((B^{-1}A)^{-1}) = Bg(B^{-1}A) = \fab{g}{B}{A}.
\]
This may be useful in the implementations to invert $R_B$ instead of $R_A$, if the former matrix is better conditioned, i.e., if $\mu_2(R_B)<\mu_2(R_A)$, where $\mu_2(X)$ is the condition number of the matrix $X$ in the 2-norm.

\section{Algorithms}\label{sec:algo}

We describe algorithms for computing functions of positive definite matrices and definite pencils, covering both state-of-the-art methods from the literature and the new approaches derived from the results in the previous section.

\subsection{Algorithms for $f(A)$}

If $A$ is Hermitian positive definite and $f$ is defined on the spectrum of $A$, the customary algorithm based on the unitary diagonalization $A=U\Lambda U^*$, where $U$ is unitary and $\Lambda=\diag(\lambda_1,\ldots,\lambda_n)$ is diagonal, is given in Algorithm \ref{1b}. 

\RestyleAlgo{ruled}
\begin{algorithm}
\LinesNumbered
\SetAlgoLined
\SetKwInOut{Input}{input}
\SetKwInOut{Output}{output}
\caption{Schur algorithm for $f(A)$}\label{1b}
\Input{$A$ Hermitian positive definite matrix\\ $f$ function defined in the spectrum of $A$} \Output{$f(A)$}
$A=U\diag(\lambda_{1},\ldots,\lambda_{n})U^*$ (Schur decomposition)\;
$F=\diag(f(\lambda_{1}),\ldots,f(\lambda_{n}))$\;
$f(A)=UFU^*$
\end{algorithm}

Our proposed algorithms are based on the formulae \eqref{eq:2} 
in Theorem \ref{thm:1}.
They use the SVD of a full-rank factorization of $A$. For computational purposes we consider $A=R^*R$ the Cholesky factorization and the two variants given by $R^*U\wh f(\Sigma)V^*$ (Algorithm \ref{2b}) and $Vf(\Sigma^2)V^*$ (Algorithm \ref{3b}).

\begin{algorithm}
\LinesNumbered
\SetAlgoLined
\SetKwInOut{Input}{input}
\SetKwInOut{Output}{output}
\caption{Cholesky-SVD algorithm for $f(A)$}\label{2b}
\Input{$A$ Hermitian positive definite matrix\\ $f$ function defined in the spectrum of $A$} \Output{$f(A)$}
$A=R^*R$ (Cholesky factorization)\;
$R=U\Sigma V^*$ (SVD decomposition)\;
$\wh F=\diag(\wh f(\sigma_1),\ldots,\wh f(\sigma_n))$ with $\wh f(z):=f(z^2)/z$\;
$f(A)=R^*U\wh FV^*$
\end{algorithm}

\begin{algorithm}
\LinesNumbered
\SetAlgoLined
\SetKwInOut{Input}{input}
\SetKwInOut{Output}{output}
\caption{Cholesky SVD algorithm for $f(A)$, variant}\label{3b}
\Input{$A$ Hermitian positive definite matrix\\ $f$ function defined in the spectrum of $A$} \Output{$f(A)$}
$A=R^*R$ (Cholesky factorization)\;
$R=U\Sigma V^*$ (SVD decomposition)\;
$F=\diag(f(\sigma_1^2),\ldots,f(\sigma_n^2))$\;
$f(A)=VFV^*$
\end{algorithm}

Algorithm \ref{1b} relies on an eigendecomposition and a product of two full matrices with a Hermitian result that require $9n^3$ arithmetic operations (ops) and $n^3$ ops, respectively \cite[Table 2]{7}. Moreover, it employs the evaluation of $f$ on $n$ numbers and the product of a diagonal matrix by a full matrix; both operations are negligible with respect to the main cost of $10 n^3$ ops.

Algorithm \ref{2b} requires a Cholesky factorization ($n^3/3$ ops), an SVD decomposition ($22n^3$ ops \cite[Table C.2]{1}), a product of two full matrices  ($2n^3$ ops), and a product of a triangular matrix by a full matrix with a Hermitian result ($n^3/3$ ops \cite[Table 2]{7}) plus some negligible operations, obtaining the overall cost of $\frac{74}{3} n^3$ ops. Algorithm \ref{3b} requires the same operations as Algorithm \ref{2b} except for a product of a triangular matrix by a full matrix.

In summary, the total cost of the Schur algorithm is $10n^3$ ops, while the cost of the Cholesky SVD Algorithms \ref{2b} and \ref{3b} is $(24+\frac{2}{3})n^3$ ops and $(24+\frac{1}{3})n^3$ ops, respectively.

\subsection{Algorithms for $Af(A^{-1}B)$}

A survey of algorithms for $\fab{f}{A}{B}$ is made in \cite{7}, where among several alternatives for computing $Af(A^{-1}B)$, the authors show that a reliable approach in terms of accuracy and computational cost is the Cholesky-Schur Algorithm \ref{4b}. 

\begin{algorithm}
\LinesNumbered
\SetAlgoLined
\SetKwInOut{Input}{input}
\SetKwInOut{Output}{output}
\caption{Cholesky-Schur algorithm for $Af(A^{-1}B)$}\label{4b}
\Input{$A,B$ Hermitian matrices, with $A$ [and $B$] positive definite\\ 
$f$ function defined in the spectrum of $A^{-1}B$} \Output{$Af(A^{-1}B)$}
$A=R_A^*R_A$,  [$B=R_B^*R_B$] (Cholesky factorization)\;
$R_A^{-*}BR_A^{-1}=U\Lambda U^*$, [$(R_BR_A^{-1})^*(R_BR_A^{-1}) = U\Lambda U^*$] (Schur decomposition)\;
$F=\diag(f(\lambda_{1}),\ldots,f(\lambda_{n}))$\;
$Af(A^{-1}B)=R_A^*UFU^*R_A$
\end{algorithm}

Here, we propose new algorithms based on formulae \eqref{eq:5} and \eqref{eq:7}.

The first two are algorithms based on the SVD of $R_BR_A^{-1}$ (or $R_AR_B^{-1}$ if $B$ is better conditioned), where $R_A$ and $R_B$ are the Cholesky factors of $A$ and $B$, respectively. Algorithm \ref{5b} uses the formula $R_B^*U\wh f(\Sigma)V^*R_A$, while Algorithm \ref{6b} uses the formula $R_A^*Vf(\Sigma^2)V^*R_A$.

\begin{algorithm}
\LinesNumbered
\SetAlgoLined
\SetKwInOut{Input}{input}
\SetKwInOut{Output}{output}
\caption{Cholesky-SVD algorithm for $Af(A^{-1}B)$}\label{5b}
\Input{$A,B$ positive definite matrices\\ $f$ function defined in the spectrum of $A^{-1}B$} \Output{$Af(A^{-1}B)$}
If $\mu_2(A)>\mu_2(B)$, set $f(x):=xf(1/x)$ and swap $A$ and $B$\;
$A=R_A^*R_B$, $B=R_B^*R_B$ (Cholesky factorization)\;
$R_BR_A^{-1}=U\diag(\sigma_1,\ldots,\sigma_n) V^*$ (SVD decomposition)\;
$\wh F=\diag(\wh f(\sigma_1),\ldots,\wh f(\sigma_n))$\;
$Af(A^{-1}B)=R_B^*UFV^*R_A$
\end{algorithm}

\begin{algorithm}
\LinesNumbered
\SetAlgoLined
\SetKwInOut{Input}{input}
\SetKwInOut{Output}{output}
\caption{Cholesky-SVD algorithm for $Af(A^{-1}B)$, variant}\label{6b}
\Input{$A,B$ positive definite matrices\\ $f$ function defined in the spectrum of $A^{-1}B$} \Output{$Af(A^{-1}B)$}
If $\mu_2(A)>\mu_2(B)$, set $f(x):=xf(1/x)$ and swap $A$ and $B$\;
$A=R_A^*R_B$, $B=R_B^*R_B$ (Cholesky factorization)\;
$R_BR_A^{-1}=U\diag(\sigma_1,\ldots,\sigma_n) V^*$ (SVD decomposition)\;
$F=\diag(f(\sigma_1^2),\ldots,f(\sigma_n^2))$\;
$Af(A^{-1}B)=R_A^*VFV^*R_A$
\end{algorithm}

A third algorithm can be derived; it is based on the GSVD of $(R_B,R_A)$ and the formula \eqref{eq:7}, see Algorithm \ref{7b}.
 
\begin{algorithm}
\LinesNumbered
\SetAlgoLined
\SetKwInOut{Input}{input}
\SetKwInOut{Output}{output}
\caption{GSVD algorithm for $Af(A^{-1}B)$}\label{7b}
\Input{$A,B$ positive definite matrices\\ $f$ function defined in the spectrum of $A^{-1}B$} \Output{$Af(A^{-1}B)$}
If $\mu_2(A)>\mu_2(B)$, set $f(x):=xf(1/x)$ and swap $A$ and $B$\;
$A=R_A^*R_B$, $B=R_B^*R_B$ (Cholesky factorization)\;
$R_A=P_A\diag(\sigma_{1,A},\ldots,\sigma_{n,A})R$, $R_B=P_B\diag(\sigma_{1,B},\ldots,\sigma_{n,B})R$ (GSVD decomposition)\;
$F=\diag(\sigma_{1,A}^2f((\sigma_{1,B}/\sigma_{1,A})^2),\ldots,\sigma_{n,A}^2f((\sigma_{n,B}/\sigma_{n,A})^2)$\;
$Af(A^{-1}B)=R^*FR$
\end{algorithm}

A variant of the Cholesky-Schur algorithm, achieving comparable accuracy and computational cost, can be derived by formulating the generalized eigenvalue problem $B - \lambda A$ and solving it via the Cholesky-Schur algorithm \cite{10}.
It is attractive because of the simple implementation: 
\[
    \verb+[U, D] = eig(B, A); V = U' * B; F = V' * f(D) * V;+
\]
We call this algorithm GEVCS.

\section{Numerical tests}\label{sec:tests}

We test the proposed algorithms on some datasets of positive definite matrices to establish their numerical performance. The tests are performed on MATLAB R2025b on a Laptop with a Core i7 processor; the implementations can be found at \url{https://github.com/b-iannazzo/fA}.

The main datasets used in the tests are made of random positive definite matrices with a linearly or logarithmically distributed spectrum in the real interval $[1,x]$, where the parameter $x$ coincides with an upper bound to the  condition number of the generated matrices, and whose eigenvectors are the orthogonal matrix arising from the QR factorization of a random matrix with normally distributed elements. We call the datasets with linearly distributed spectrum \verb+randn1+ and the one with logarithmically distributed spectrum \verb+randn2+.

We also ran the same tests, not reported here, with random matrices constructed as $(A^*A)^{1/2}$, where $A$ is a random matrix with normally distributed elements, obtaining similar results.

\subsection{Algorithms for $f(A)$}

The algorithms for $f(A)$ that we used for comparison are the following.
\begin{itemize}
\item \verb+matlab+, the mere application of \verb+f(A)+ in MATLAB;
\item \verb+Schur+ [Algorithm \ref{1b}]:\quad the Schur algorithm where the Schur decomposition / eigendecomposition is computed with \verb+schur(A)+ (is equivalent to using \verb+eig(A)+);
\item \verb+choleskysvd+  [Algorithm \ref{2b}]:\quad the Cholesky SVD algorithm with the formula $f(A)=R^*U\wh f(\Sigma)V^*$, with $\wh f(x)=f(x^2)/x$;
\item \verb+choleskysvd2+  [Algorithm \ref{3b}]:\quad the Cholesky SVD algorithm with the formula $f(A)=Vf(\Sigma^2) V^*$.
\end{itemize}

As a first test, we compute the positive definite cube root $A^{1/3}$ of $N=50$ matrices of size $n=50$ from the dataset \verb+randn1+ and condition numbers $10^2$ and $10^{12}$, respectively. We compare the means 
of the forward errors $\varepsilon$ of the computed solution $\wt F$ with respect to a reference solution $F$ in the Frobenius norm, namely
\begin{equation}\label{eq:10}
    \varepsilon = \frac{\|\wt F-F\|}{\|F\|}.
\end{equation}
The solution $F$ is obtained by computing $f(A)$, with $f(z)=z^{1/3}$, in variable-precision arithmetic with 40 digits and rounding the outcome to double.

\begin{figure}[ht]
\begin{center}
\includegraphics[width=12cm]
{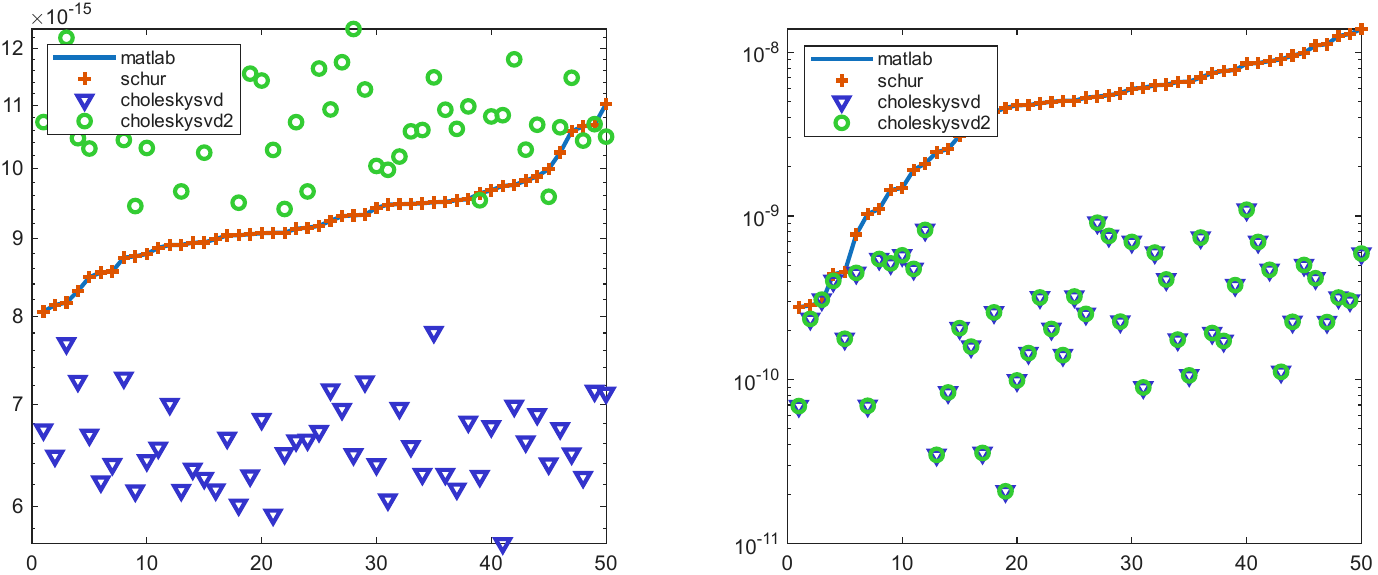}
\caption{Comparison of the forward error of the algorithms for $f(z)=z^{1/3}$ applied to $50$ matrices of size $50$ and condition number $\mu_2(A)=10^2$ (left) and $\mu_2(A)=10^{12}$ (right).}\label{1f}
\end{center}
\end{figure}

The results are displayed in Figure \ref{1f}, namely, for each generated matrix $A_i$, the pair $(i,\varepsilon_i)$ is plotted for $i=1,\ldots,N$, where $\varepsilon_i$ is the error given by equation \eqref{eq:10} applied for $F=f(A_i)$. Here,  the matrices are ordered by increasing error with respect to the solution obtained by the MATLAB built-in algorithm. As one can see, the graphs of \verb+matlab+ and \verb+schur+ almost overlap, indicating that MATLAB uses the Schur algorithm. On the other hand, for large condition numbers \verb+choleskysvd+ and \verb+choleskysvd2+ work similarly and slightly better than \verb+schur+ in almost all cases. 
For moderate condition numbers, only \verb+choleskysvd+ works better than \verb+schur+, even though the error is small for all algorithms with negligible differences, being of the order $10^{-15}$ for all the algorithms.

Similar results can be obtained using the function $\log(x)$ and different sizes of the matrices. 

We repeat the test letting the condition number vary from $10$ to $10^{15}$ on $50$ random (\verb+randn1+) positive definite matrices of size $20$ and computing the mean of the errors. The functions that we consider are $f(x)=x^{-1/2}$, $x^{0.99}$, $\log(x)$ and $W_0(x)$, where $W_0(x)$ is the branch 0 of the Lambert $W$ function \cite{9.1}.

\begin{figure}[ht]
\begin{center}
\includegraphics[width=12cm]
{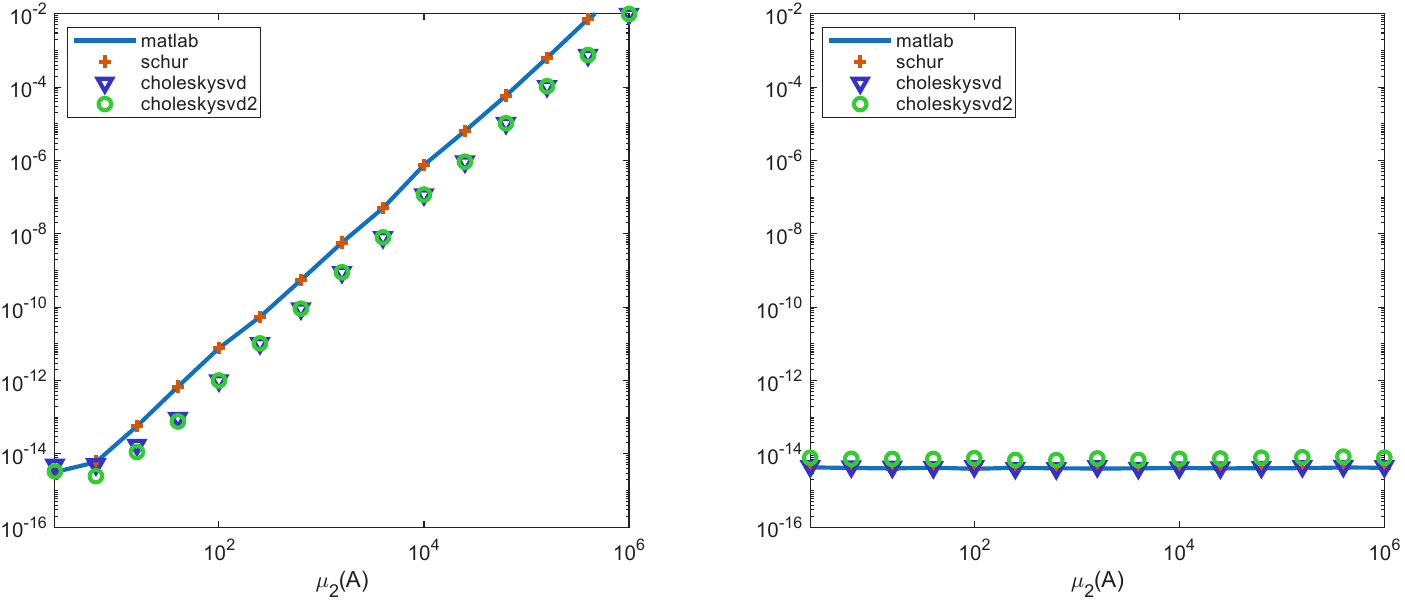}
\includegraphics[width=12cm]
{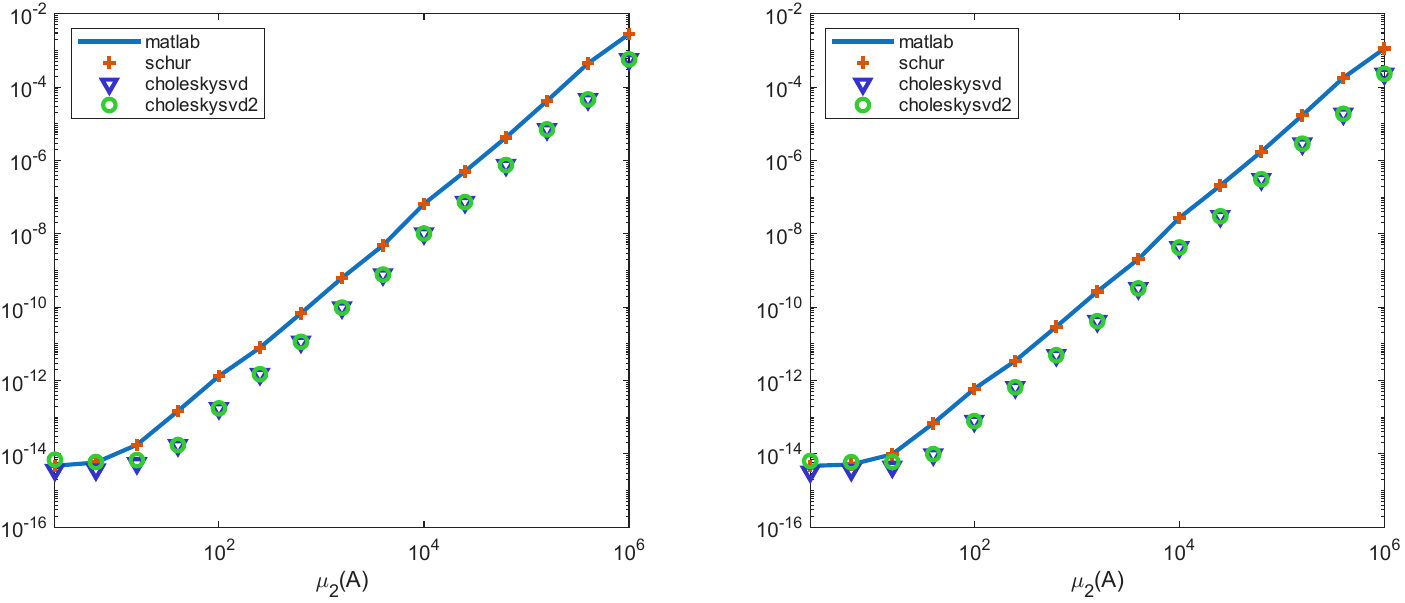}
\caption{Comparison of the algorithms for matrices with increasing condition number and for the functions $x^{-1/2}$, $x^{0.99}$, $\log(x)$ and $W_0(x)$ (in lexicographic order).
}\label{2f}
\end{center}
\end{figure}

The results are drawn in Figure \ref{2f}:  the \verb+choleskysvd+ algorithm performs usually better than the \verb+schur+ algorithm for the functions $x^{-1/2}$, $\log(x)$ and $W_0(x)$. For $x^{0.99}$, the results of \verb+choleskysvd+ are worse in the majority of cases, even though the differences are negligible, as the error is small, of the order of $10^{-14}$ for all the algorithms. The algorithm \verb+choleskysvd+ also usually works slightly better than \verb+choleskysv2+, but the results are very similar.

Finally, we compare the CPU time of the algorithms for computing $f(A)$ in MATLAB. In Table \ref{1d}, the median CPU time of $50$ executions of the algorithms is reported.
The algorithms based on SVD show a larger CPU time with respect to the ones using the Schur decomposition, as predicted by the analysis.

\begin{table}[ht]
\begin{center}
\begin{tabular}{c|cccc}
Size & \verb+matlab+ & \verb+schur+ & \verb+choleskysvd+ & \verb+choleskysvd2+\\\hline
 200 & 0.0047 & 0.0049 & 0.0083 & 0.0067\\
 400 & 0.0123 & 0.0125 & 0.0220 & 0.0306\\
 800 & 0.0645 & 0.0732 & 0.1342 & 0.1494\\
1600 & 0.4625 & 0.5382 & 1.1848 & 1.1687\\
3200 & 4.0864 & 4.6610 & 10.8532 & 10.6567\\
\end{tabular}
\end{center}
\caption{Median CPU time of 50 runs of the algorithms for $f(A)$.}\label{1d}
\end{table}

\subsection{Algorithms for $Af(A^{-1}B)$}

The algorithms for $Af(A^{-1}B)$ that we used for comparison are the following. \begin{itemize}
\item \verb+choleskyschur+ [Algorithm \ref{4b}]: the Cholesky-Schur algorithm where the Schur decomposition is computed with the MATLAB command \verb+schur+ (the command \verb+eig+ yields the same results);
\item \verb+choleskysvd+ [Algorithm \ref{5b}]:  the Cholesky SVD algorithm with the formula $f(A)=R_B^*U\wh f(\Sigma)V^*R_A$, where $\wh f(x) = f(x^2)/x$;
\item \verb+choleskysvd2+ [Algorithm \ref{6b}]:  the Cholesky SVD algorithm with the formula $f(A)=R_A^*V f(\Sigma^2) V^*R_A$;
\item \verb+gsvd+ [Algorithm \ref{7b}]:  the algorithm based on the Generalized Singular Value Decomposition.
\item \verb+gepcs+: the algorithm based on the eigenvalues of the pencil $B-\lambda A$ computed with the Cholesky-Schur algorithm.
\end{itemize}
In all the algorithms, except \verb+gepcs+, $A$ and $B$ are swapped if $\mu(R_B)<\mu(R_A)$.

We first consider $z^{1/3}$ for $50$ random matrices of size $50$ from the dataset \verb+randn2+ and where the condition numbers of $A$ and $B$ are $(10^2,10^2)$ and $(10^{12},10^{10})$, respectively. The measure of accuracy is the forward error in the Frobenius norm, with respect to a reference solution, as in \eqref{eq:10}.

\begin{figure}[ht]
\begin{center}
\includegraphics[width=12cm]{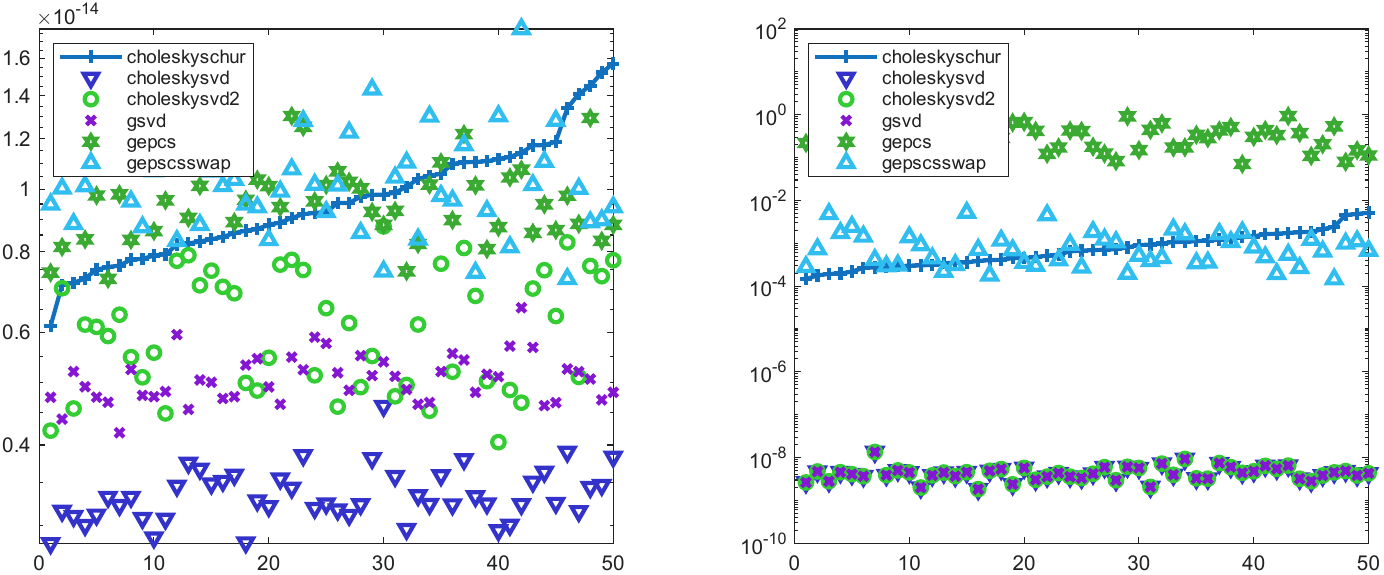}
\caption{Comparison of the forward error of the algorithms for $f(z)=z^{1/3}$ applied to $100$ pairs of matrices of size $20$ (from the dataset {\tt randn2}) and condition number $\mu_2(A)=10^2,\mu_2(B)=10^2$ (left) and $\mu_2(A)=10^{12},\mu_2(B)=10^{10}$ (right).
The algorithm {\tt gepcsswap} corresponds to {\tt gepcs} with the matrices $A$ and $B$ swapped if $\mu(A)>\mu(B)$.
}\label{3f}
\end{center}
\end{figure}

The results are displayed in Figure \ref{3f}, where the matrices are ordered by increasing error in the \verb+choleskyschur+ algorithm. In this case, the gain of the Cholesky SVD algorithms \verb+choleskysvd+ and \verb+choleskysvd2+ and the \verb+gsvd+ algorithm with respect to the Cholesky Schur algorithms is more pronounced with respect to the case of one single matrix; and for large condition numbers of the data, the gain in accuracy can be significant.

We note that the algorithm based on the MATLAB command \verb+eig+ (namely \verb+gepcs+) suffers from the bad conditioning of $A$ when the swap is needed, as shown in the right panel of Figure \ref{3f}. In this case, swapping the matrices (\verb+gepcsswap+ in the figure) aligns this algorithm with the Cholesky Schur.

The differences among the Cholesky SVD algorithms and the GSVD algorithm are marginal, with  moderately better results for \verb+choleskysvd+.

Similar results can be obtained using the functions $\sqrt{x}$ and $\log(x)$ and different sizes of the matrices. 

\begin{figure}[ht]
\begin{center}
\includegraphics[width=12cm]{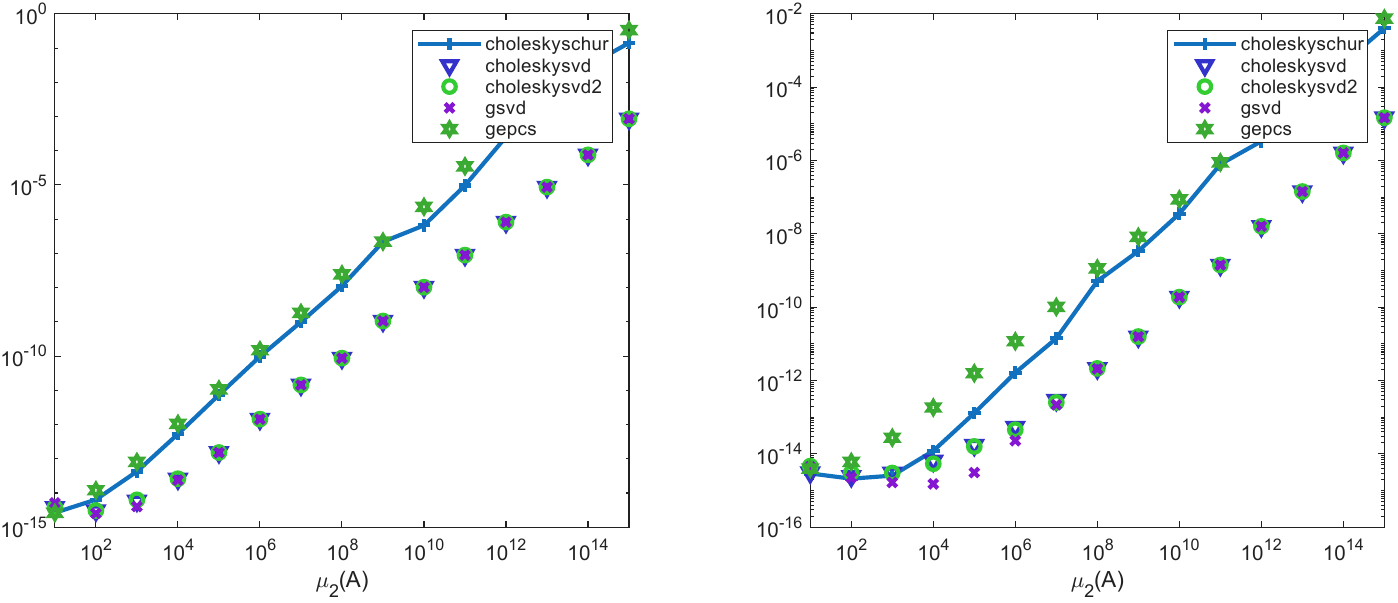}
\includegraphics[width=12cm]{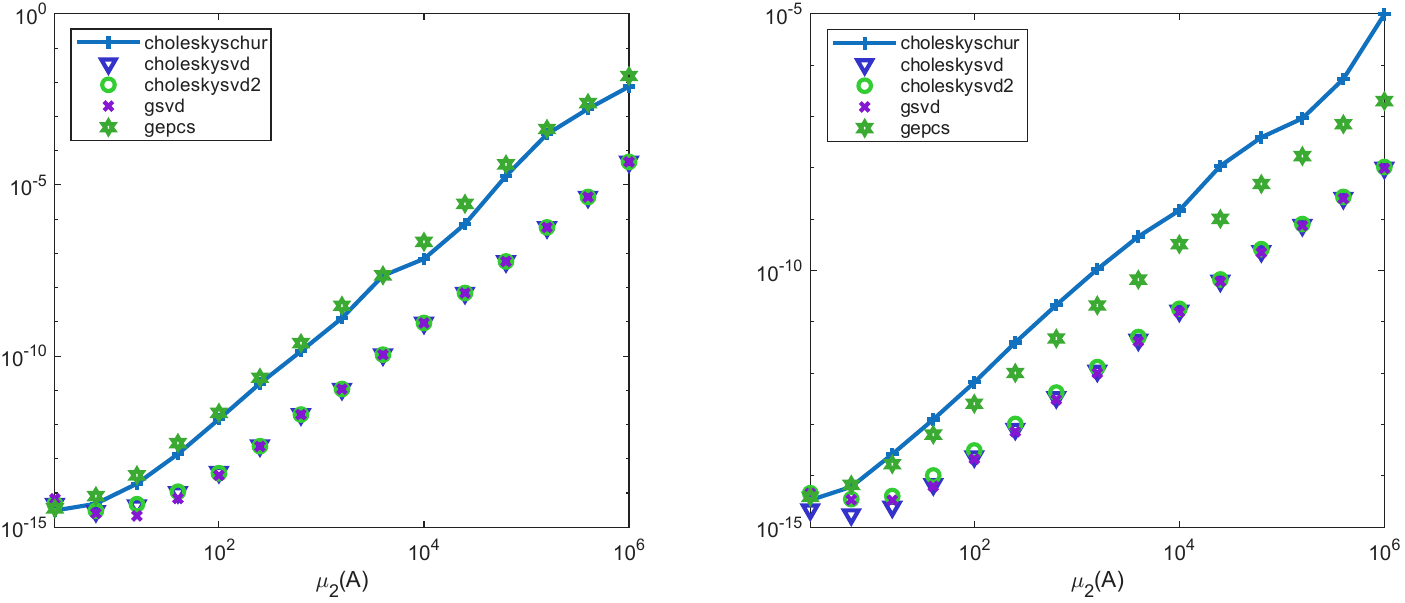}
\caption{Comparison of the algorithms for the functions $x^{-1/2}$, $x^{0.99}$, $\log(x)$ and $W_0(x)$ (in lexicographic order).}\label{4f}
\end{center}
\end{figure}

We repeat the test letting the condition number of both matrices vary from $10$ to $10^{15}$ and computing the mean over $50$ tests with matrices of size $20$ (from dataset \verb+randn2+) for the functions $f(x)=x^{-1/2}$, $x^{0.99}$, $\log(x)$ and $W_0(x)$.
As we can see from Figure \ref{4f},
in this case the Cholesky SVD algorithms outperform the Cholesky Schur algorithms for large condition numbers.

As a last test, we compare the CPU time required by the algorithms for computing $Af(A^{-1}B)$. In Table \ref{2d}, the median of the CPU time of $50$ executions of the algorithms is reported. All algorithms are implemented with the swap procedure. As in the computation of $f(A)$, the algorithms based on SVD show a larger CPU time with respect to the ones using the Schur decomposition. We note that the GSVD requires much more time to get the results.

\begin{table}[ht]
\begin{center}

\begin{tabular}{c|ccccc}
Size & \verb+choleskyschur+ & \verb+choleskysvd+ & \verb+choleskysvd2+ & \verb+gsvd+ & \verb+gepcsswap+\\\hline
 200 & 0.0061 & 0.0081 & 0.0080 & 0.0133 & 0.0061\\
 400 & 0.0344 & 0.0425 & 0.0432 & 0.0681 & 0.0317\\
 800 & 0.1957 & 0.2412 & 0.2429 & 0.4026 & 0.1838\\
1600 & 1.6101 & 2.0623 & 2.0570 & 3.4597 & 1.5639\\
3200 & 11.0458 & 16.2759 & 16.2718 & 28.1651 & 10.9208\\
\end{tabular}

\end{center}
\caption{CPU time of the algorithms for $Af(A^{-1}B )$.}\label{2d}
\end{table}

\section{Conclusions}

We have obtained formulae for $f(A)$ and $Af(A^{-1}B)$ for $A$ and $B$ positive definite matrices involving the SVD factorization of a function of a full-rank factorization of $A$ and $B$. These formulae have been related to the polar decomposition and generalized matrix functions (matrix pseudofunctions).

This has led us to the design of Cholesky SVD algorithms that, while requiring a larger CPU time, 
are competitive with respect to the state-of-the-art algorithms in terms of accuracy of the computed solution.

\bibliography{bib}

@Article{11,
  author = "Drmač, Zlatko",
  title = "Numerical Methods for Accurate Computation of the Eigenvalues Of
                  {Hermitian} Matrices and the Singular Values of General
                  Matrices",
  journal = "SeMA",
  year = 2020,
  volume = 78,
  number = 1,
  pages = "53–92",
  month = Aug,
  doi = "10.1007/s40324-020-00229-8"
  }

@book {1,
    AUTHOR = {Higham, Nicholas J.},
     TITLE = {Functions of matrices},
      NOTE = {Theory and computation},
 PUBLISHER = {Society for Industrial and Applied Mathematics (SIAM),
              Philadelphia, PA},
      YEAR = {2008},
     PAGES = {xx+425},
      ISBN = {978-0-89871-646-7},
       DOI = {10.1137/1.9780898717778},
       URL = {https://doi.org/10.1137/1.9780898717778},
}

@article {1.2,
    AUTHOR = {Iannazzo, Bruno and Porcelli, Margherita},
     TITLE = {The {R}iemannian {B}arzilai-{B}orwein method with nonmonotone
              line search and the matrix geometric mean computation},
   JOURNAL = {IMA J. Numer. Anal.},
  FJOURNAL = {IMA Journal of Numerical Analysis},
    VOLUME = {38},
      YEAR = {2018},
    NUMBER = {1},
     PAGES = {495--517},
      ISSN = {0272-4979,1464-3642},
       DOI = {10.1093/imanum/drx015},
       URL = {https://doi.org/10.1093/imanum/drx015},
}

@phdthesis{2,
  author  = {Iannazzo, Bruno},
  title   = {Numerical Solution of Certain Nonlinear Matrix Equations},
  school  = {Universit\`a di Pisa},
  year    = {2007},
  type    = {Ph.D. Thesis}
}

@article {3,
    AUTHOR = {Iannazzo, Bruno},
     TITLE = {The geometric mean of two matrices from a computational
              viewpoint},
   JOURNAL = {Numer. Linear Algebra Appl.},
  FJOURNAL = {Numerical Linear Algebra with Applications},
    VOLUME = {23},
      YEAR = {2016},
    NUMBER = {2},
     PAGES = {208--229},
      ISSN = {1070-5325,1099-1506},
       DOI = {10.1002/nla.2022},
       URL = {https://doi.org/10.1002/nla.2022},
}

@article {4,
    AUTHOR = {Bini, Dario A. and Iannazzo, Bruno},
     TITLE = {Computational aspects of the geometric mean of two matrices: a
              survey},
   JOURNAL = {Acta Sci. Math. (Szeged)},
  FJOURNAL = {Acta Universitatis Szegediensis. Acta Scientiarum
              Mathematicarum},
    VOLUME = {90},
      YEAR = {2024},
    NUMBER = {3-4},
     PAGES = {349--389},
      ISSN = {0001-6969,2064-8316},
       DOI = {10.1007/s44146-024-00155-5},
       URL = {https://doi.org/10.1007/s44146-024-00155-5},
}

@article {5.1,
    AUTHOR = {Bhatia, Rajendra and Holbrook, John},
     TITLE = {Riemannian geometry and matrix geometric means},
   JOURNAL = {Linear Algebra Appl.},
  FJOURNAL = {Linear Algebra and its Applications},
    VOLUME = {413},
      YEAR = {2006},
    NUMBER = {2-3},
     PAGES = {594--618},
      ISSN = {0024-3795,1873-1856},
       DOI = {10.1016/j.laa.2005.08.025},
       URL = {https://doi.org/10.1016/j.laa.2005.08.025},
}

@article {5.2,
    AUTHOR = {Arioli, Mario and Kourounis, Drosos and Loghin, Daniel},
     TITLE = {Discrete fractional {S}obolev norms for domain decomposition
              preconditioning},
   JOURNAL = {IMA J. Numer. Anal.},
  FJOURNAL = {IMA Journal of Numerical Analysis},
    VOLUME = {33},
      YEAR = {2013},
    NUMBER = {1},
     PAGES = {318--342},
      ISSN = {0272-4979,1464-3642},
       DOI = {10.1093/imanum/drr024},
       URL = {https://doi.org/10.1093/imanum/drr024},
}

@article {6,
    AUTHOR = {Hawkins, J. B. and Ben-Israel, A.},
     TITLE = {On generalized matrix functions},
   JOURNAL = {Linear and Multilinear Algebra},
  FJOURNAL = {Linear and Multilinear Algebra},
    VOLUME = {1},
      YEAR = {1973},
    NUMBER = {2},
     PAGES = {163--171},
      ISSN = {0308-1087,1563-5139},
       DOI = {10.1080/03081087308817015},
       URL = {https://doi.org/10.1080/03081087308817015},
}

@misc{7,
AUTHOR = {Bini, Dario A. and Fasi, Massimiliano and Iannazzo, Bruno},
TITLE = {Computing matrix functions associated with a {Hermitian-definite pencil}},
NOTE = {to appear in IMA J. Numer. Anal.},
YEAR = {2026},
}

@article {8.1,
    AUTHOR = {Van Loan, Charles F.},
     TITLE = {Generalizing the singular value decomposition},
   JOURNAL = {SIAM J. Numer. Anal.},
  FJOURNAL = {SIAM Journal on Numerical Analysis},
    VOLUME = {13},
      YEAR = {1976},
    NUMBER = {1},
     PAGES = {76--83},
      ISSN = {0036-1429},
       DOI = {10.1137/0713009},
       URL = {https://doi.org/10.1137/0713009},
}

@article {8.2,
    AUTHOR = {Paige, C. C. and Saunders, M. A.},
     TITLE = {Towards a generalized singular value decomposition},
   JOURNAL = {SIAM J. Numer. Anal.},
  FJOURNAL = {SIAM Journal on Numerical Analysis},
    VOLUME = {18},
      YEAR = {1981},
    NUMBER = {3},
     PAGES = {398--405},
      ISSN = {0036-1429},
       DOI = {10.1137/0718026},
       URL = {https://doi.org/10.1137/0718026},
}

@article {9.1,
    AUTHOR = {Corless, R. M. and Gonnet, G. H. and Hare, D. E. G. and
              Jeffrey, D. J. and Knuth, D. E.},
     TITLE = {On the {L}ambert {$W$} function},
   JOURNAL = {Adv. Comput. Math.},
  FJOURNAL = {Advances in Computational Mathematics},
    VOLUME = {5},
      YEAR = {1996},
    NUMBER = {4},
     PAGES = {329--359},
      ISSN = {1019-7168,1572-9044},
       DOI = {10.1007/BF02124750},
       URL = {https://doi.org/10.1007/BF02124750},
}

@article{10,
title={A new look at the Riemannian manifold of positive definite matrices},
author={Marco Congedo and Rajendra Bhatia and Florent Bouchard},
journal={Transactions on Machine Learning Research},
issn={2835-8856},
year={2026},
url={https://openreview.net/forum?id=txJmrkxLxk},
note={}
}
\bibliographystyle{abbrv}

\section{Appendix}

We perform a numerical analysis of the behaviour of Algorithms \ref{1b} (Schur algorithm) and \ref{3b} (Cholesky SVD variant) in finite-precision arithmetic. We show that if Algorithms \ref{1b} and \ref{3b} rely on mixed forward-backward-stable procedures for the Schur and SVD decompositions, then they are also mixed forward-backward-stable, and we provide error bounds.

First, we recap some results on the conditioning of primary matrix functions for a better understanding.

\subsection{Conditioning}
We denote by $\D f(A) :\mathbb C^{n\times n}\to \mathbb C^{n\times n}$ 
the Fr\'echet derivative of $f$ at $A$. Thus, $\D f(A)[H]$ is the directional
derivative of $f$ at $A$ in the direction $H \in\mathbb  C^{n\times n}$, namely
\[
\D f(A)[H] = \lim_{\varepsilon \to 0}\frac{1}{\varepsilon}
(f(A + \varepsilon  H) - f(A)).
\]

Recall that if $\mu$ and $\lambda$ are in the domain of $f$, then
\[
f[\lambda,\mu] := \left\{\begin{array}{ll}
\displaystyle\frac{f(\lambda)-f(\mu)}{\lambda-\mu}, & \lambda\ne\mu,\\
f'(\lambda), & \lambda=\mu.\end{array}\right.
\]
is the divided difference of $f(x)$ at $(\lambda,\mu)$.

For an  induced  matrix norm,  $\|\cdot\|$
the (relative) condition number of $f(A)$ is
\begin{equation}\label{eq:dfa}
    \cond(f;A) = \frac{\|A\|}{\|f(A)\|}\|\D f(A)\|.
\end{equation}

With the Frobenius norm, since $A$ is positive definite, we have
\[
    \|A\|_F \le \sqrt{n}\|A\|_2 =\sqrt{n}\max_{i=1,\ldots,n} \lambda_i,\qquad
    \max_{i=1,\ldots,n}|f(\lambda_i)|=\|f(A)\|_2\le \|f(A)\|_F,
\]
where $\lambda_i$ are the eigenvalues of $A$.  Since the induced norm of the Frobenius norm is the spectral norm and $\D f(A)$ is Hermitian with eigenvalues $f[\lambda_i,\lambda_j]$ for $i,j=1,\ldots,n$,
we get
\[
    \|\D f(A)\|_2=\max|f[\lambda_i,\lambda_j]|.
\]

Collecting these relations, we get the bound for the condition number in the Frobenius norm
\begin{equation}
    \cond(f;A) = \frac{\|A\|_F}{\|f(A)\|_F}
    \|\mathcal Df(A)\|_2\le \sqrt{n}\frac{\max_i \lambda_i}{\max_i |f(\lambda_i)|}\max_{i,j} |f[\lambda_i,\lambda_j]|.
\end{equation}
For instance, if $f$ is the square root, with $M=\max_i\lambda_i$ and $m=\min_i\lambda_i$, we get 
\[
\cond(\sqrt{x};A)\le \sqrt{n}\frac{M}{\sqrt{M}}\frac{1}{2\sqrt{m}} = \frac{\sqrt{n}}{2}\sqrt{\mu(A)}.
\]

\subsection{Error analysis of the algorithms for $f(A)$}

To perform an error analysis of the algorithms for $f(A)$, we use a mixed forward-backward error analysis as the machine precision $\varepsilon\rightarrow 0$, we use the notation $\doteq$ and $\dot\leq$ for first-order approximations with respect to $\varepsilon$. 

The Frobenius and the spectral norm of  a matrix $A$, denoted by $\|A\|_F$ and $\|A\|$, respectively, satisfy the bounds $\|A\|\le\|A\|_F\le\sqrt n\|A\|$.

Here, we recall the following known bounds for the backward error of the numerical linear algebra operations used in the analysis.

\begin{itemize}
\item We have \cite[Section 4.1]{7}:
\begin{equation}\label{eq6:1}
\begin{split}
&\|AB\|_F\le\|A\|_*\|B\|_*,\quad \|ABC\|_F\le\|A\|_*\|B\|_*\|C\|_*\\
&\|\hbox{fl}(AB)-AB\|_F\le n^\frac{3}{2} \|A\|_*\|B\|_*\varepsilon,\\ 
&\|\hbox{fl}(\hbox{fl}(AB)C)-ABC\|_F\le 2n^\frac{3}{2} \|A\|_*\|B\|_*\|C\|_*\varepsilon,
\end{split}
\end{equation}
where $\|\cdot\|_*=\|\cdot\|_F$ in only one factor in each of the above products, while the remaining *-norms are spectral norms. A similar bound, i.e., $3 n^\frac{3}{2}\|A\|_*\|B\|_*\|C\|_*\|D\|_*\varepsilon$,   can be obtained for the error in the product of 4 matrices $A,B,C,D$.

\item Let $A=R^*R$ be the Cholesky factorization and let $\widetilde R$ be the matrix computed in floating-point arithmetic in place of $R$; the backward error is the matrix $\Delta$ such that
$A+\Delta = \wt R^*\wt R$. Moreover, $|\Delta_{ij}|\,\dot\le\, (n+1)\sqrt{a_{ii}a_{jj}}\varepsilon$, and we get the bound \cite[Eq. (4.5)]{7}
\begin{equation}\label{eq6:2}
    \|\Delta\|_F\,\dot\le\,  (n+1)\|A^\frac{1}{2}\|_F^2\varepsilon
    \le n(n+1)\|A\|\varepsilon,\quad \Delta=\wt R^*\wt R-A,
\end{equation}
where we have used $\|A^{\frac{1}{2}}\|_F^2\le n\|A^{\frac{1}{2}}\|_2^2 = n\|A\|_2$.
\item Let $A=U^*\Lambda U$ be the Schur decomposition of the positive definite matrix $A$ and let $\wt U,\wt \Lambda$ be the corresponding approximations of  $U$ and $\Lambda$, respectively, computed in floating-point arithmetic using a tridiagonalization or Jacobi algorithm. It can be proved that there exists $\wt E_U$ such that $\wt U+\wt E_U$ is unitary and \cite[Thm. 3.3]{11}
\begin{equation}\label{eq6:3}
\begin{split}
    &A+\Delta = (\wt U+\wt E_U)\wt \Lambda (\wt U+\wt E_U)^*,\\
    &\|\wt E_U\|_F\,\dot\le\, \gamma n\varepsilon,
    \quad \|\wt U\|\,\dot\le\, 1+\gamma n\varepsilon,\\
    &\|\Delta\|_F\,\dot\le\, q(n) \|A\|_F\varepsilon\le 
\sqrt{n}
q(n)\|A\|\varepsilon,
\end{split}
\end{equation}
where $\gamma$ is a positive constant and $q(n)$ is a moderately growing function. Moreover by Weyl's theorem we can assume that $|\lambda_i-\wt \lambda_i|\le q(n)\|A\|\varepsilon$, where $\lambda_i$ and $\wt \lambda_i$ are the ordered eigenvalues of $\Lambda$ and $\wt \Lambda$, respectively (see \cite{7}).
\item Let $B=U\Sigma V^*$ be the SVD decomposition of the matrix $B$. 
For the matrices $\wt U$, $\wt\Sigma$ and $\wt V$ computed in floating-point arithmetic in place of $U$, $\Sigma$ and $V$, it can be proved,  \cite[Sect. 4.1]{11}, that there exist matrices $\wt E_U$, $\wt E_V$ such that $\wt U+\wt E_U$ and $\wt V+\wt E_V$ are unitary, and 
\begin{equation}\label{eq6:4}
\begin{split}
    &B+\Delta = (\wt U+\wt E_U) \wt \Sigma (\wt V+\wt E_V)^*,\\
    &\|\wt E_U\|_F\,\dot\le\,  \wt\gamma n\varepsilon,
    \quad \|\wt E_V\|_F\,\dot\le\, \wt\gamma n \varepsilon,\quad \|\wt U\|\,\dot\le\, 1+\wt\gamma n\varepsilon,\quad \|\wt V\|\,\dot\le\, 1+\wt\gamma n \varepsilon,\\
    &\|\Delta\|_F\,\dot\le\, \wt q(n)\|B\|_F\varepsilon,
\end{split}
\end{equation}
where $\wt\gamma$ is a positive constant and $\wt q(n)$ is a moderately growing function of the size $n$.

\item We also make use of the following property
\begin{equation}\label{eq6:5}
    (A+E)^{-1}-A^{-1} = 
    -A^{-1}EA^{-1}+o(\|E\|),
\end{equation}
as $E\rightarrow 0$.
\end{itemize}

First, we analyze the customary algorithm for functions of positive definite matrices (Algorithm \ref{1b}); then we consider a variant of the Cholesky SVD algorithm (Algorithm \ref{3b}). The analysis of Algorithm \ref{2b} is not reported; it is formally identical to that of Algorithm \ref{3b} but yields worse error bounds.

\subsubsection{The Schur algorithm: Algorithm \ref{1b}}
We perform a mixed forward-backward analysis, using the mixed forward-backward error bound \eqref{eq6:3} for the Schur form, and the forward error for all the subsequent operations. Denoting $\wt U$ and $\wt\Lambda$ the matrices computed in floating-point arithmetic in place of $U$ and $\Lambda$ in the Schur decomposition $A=U\Lambda U^*$, in view of \eqref{eq6:3}, we have

\begin{itemize}
\item[(i)] $\wt A:=A+\Delta = (\wt U+\wt E_1) \wt \Lambda (\wt U+\wt E_1)^*$;
\item[(ii)] $\wt F' := \fl(f(\wt \Lambda)) = f(\wt \Lambda)+\wt E_2$;
\item[(iii)] $\wt F := \fl(\wt U\wt F'\wt U^*) = \wt U\wt F'\wt U^*+\wt E_3$.
\end{itemize}

The triangle inequality of the norm yields
\begin{equation}\nonumber
\begin{split}
    \|\wt F-f(A)\|_F
    & \le 
    \|\wt F - \wt U\wt F'\wt U^*\|_F\\
    & +\|\wt U\wt F'\wt U^*-\wt Uf(\wt \Lambda)\wt U^*\|_F
    \\    
    & + \|\wt Uf(\wt \Lambda)\wt U^*-(\wt U+\wt E_1)f(\wt \Lambda)(\wt U+\wt E_1)^*\|_F\\
    & + \|(\wt U+\wt E_1)f(\wt \Lambda)(\wt U+\wt E_1)^*-f(A)\|_F.
\end{split}
\end{equation}
Now we bound the four summands on the right-hand side of the above inequality.

For the first term, in view of \eqref{eq6:1}, using the bound $\|\wt U\|\,\dot\le\, 1+\wt\gamma n \varepsilon$, we have
\begin{equation}\nonumber \begin{split}
    \|\wt F-\wt U\wt F'\wt U^*\|_F&= \|\wt E_3\|\le2n^\frac{3}{2}\|\wt U\|^2\|\wt F'\|_F\varepsilon
    \,\dot\le\, 2n^\frac{3}{2} \|f(A)\|_F\varepsilon.
\end{split}\end{equation}

For the second, since $\|\wt U\|\,\dot\le\, 1+\wt\gamma n \varepsilon$, we have
\begin{equation}\nonumber \begin{split}
    \|\wt U\wt F'\wt U^*-\wt Uf(\wt \Lambda)\wt U^*\|_F &= \|\wt U\wt E_2\wt U^*\|_F\le \|\wt U\|^2\|\wt E_2\|_F\,\dot\le\, \|\wt E_2\|_F
    \\ &\,\dot\le\, \sqrt n\| \wt E_2\|\doteq\sqrt n\max_i|\hbox{fl}(f(\lambda_i))-f(\lambda_i)|.
    \end{split}
\end{equation}

For the third, relying on \eqref{eq6:3} we obtain
\begin{equation}\nonumber
    \begin{split}
    \|\wt Uf(\wt \Lambda)\wt U^*&-(\wt U+\wt E_1)f(\wt \Lambda)(\wt U+\wt E_1)^*\|_F
     \doteq \|\wt Uf(\wt \Lambda)\wt E_1^*\|_F
    +\|\wt E_1f(\wt \Lambda)\wt U^*\|_F \\
    & \le 2\|\wt U\|\,\|f(\wt \Lambda)\|\,\|\wt E_1\|_F
    \,\dot\le\, 2\|\wt E_1\|_F \|f(A)\|\\
    &
    \,\dot\le\, 2\gamma n \|f(A)\|\varepsilon.
    \end{split}
\end{equation}

For the last term, since $\wt U+\wt E_1$ is unitary,   relying on \eqref{eq6:3}, with $\Delta=(\wt U+\wt E_1)\wt\Lambda(\wt U+\wt E_1)^*-A$, and on the equation
$\|\mathcal D f(A)\|= (\|f(A)\|_F/\|A\|_F)\hbox{cond}(f;A) $ derived from \eqref{eq:dfa}, we get 
\begin{equation}\nonumber
    \begin{split}
    \|(\wt U+\wt E_1)f(\wt \Lambda)(\wt U+\wt E_1)^*&-f(A)\|_F  = \|f((\wt U+\wt E_1)\wt \Lambda(\wt U+\wt E_1)^*)-f(A)\|_F\\
    & = \|f(A+\Delta)-f(A)\|_F
    \doteq \|\mathcal D f(A)[\Delta]\|_F\\
    & \,\dot\le\,\|\mathcal D f(A)\|\|\Delta\|_F
    \,\dot\le\, q(n)\|\mathcal D f(A)\|\|A\|_F\varepsilon \\
    &= \sqrt n q(n) \cond(f; A)\|f(A)\|_F\varepsilon .
    \end{split}
\end{equation}

Summarizing, the error $\|\wt F-f(A)\|_F$ generated by Algorithm \ref{1b} is bounded by
\begin{equation}\nonumber
\begin{split}
&\|\wt F-f(A)\|_F\,\dot\le\, 
\mathcal E_1+\mathcal E_2+\mathcal E_3,\\
&\mathcal E_1= 2n^\frac{3}{2} \|f(A)\|_F \varepsilon +2\gamma n\|f(A)\| \varepsilon,\\
&\mathcal E_2=\sqrt n q(n)\|f(A)\|_F\,\hbox{cond}(f;A)\varepsilon,\\
&\mathcal E_3=\sqrt n\max_i|\hbox{fl}(f(\lambda_i))-f(\lambda_i)|.
\end{split}
\end{equation}

\subsubsection{The variant of the Cholesky-SVD algorithm: Algorithm \ref{3b}}
 Similarly, concerning Algorithm 3, we have
\begin{itemize}
\item[(j)] $\wt A:=A+\Delta_1 = \wt R^*\wt R$;
\item[(jj)] $\wt R_2 :=\wt R+\Delta_2 = (\wt U+\wt E_1)\wt \Sigma(\wt V+\wt E_2)^*$, where $\wt U\wt \Sigma\wt V^*$ is the computed SVD of $\wt R$ in floating point arithmetic;
\item[(jjj)] $\wt F' := \fl(f(\wt \Sigma^2)) = f(\wt \Sigma^2)+\wt E_3$;
\item[(jv)] $\wt F := \fl(\wt V\wt F'\wt V^*) = \wt V(\wt F')\wt V^*+\wt E_4$;
\end{itemize}

And in summary, we get
\begin{equation}\nonumber
    \begin{split}
    \|\wt F-f(A)\|_F & \le \|\wt F-\wt V\wt F'\wt V^*\|_F\\
    & +\|\wt V\wt F'\wt V^*-\wt Vf(\wt \Sigma^2)\wt V^*\|_F\\
    & +\|\wt Vf(\wt \Sigma^2)\wt V^*-(\wt V+\wt E_2)f(\wt \Sigma^2)(\wt V+\wt E_2)^*\|_F\\
    & +\|(\wt V+\wt E_2)f(\wt\Sigma^2)(\wt V+\wt E_2)^*-f((\wt R+\Delta_2)^*(\wt R+\Delta_2))\|_F\\
    & +\|f((\wt R+\Delta_2)^*(\wt R+\Delta_2))-f(A)\|_F.
    \end{split}
\end{equation}
We bound the five summands on the left-hand side using $\Sigma^2=\Lambda$.

For the first term, since $\|\wt V\|\,\dot\le\, 1+\wt\gamma n\varepsilon$ (compare with \eqref{eq6:4}), from \eqref{eq6:1} we get, 
\[
    \|\wt F - \wt V \wt F'\wt V^*\|_F
    =\|\wt E_4\|_F\,\dot\le\, 2n^\frac{3}{2} \|f(\Sigma^2)\|_F\varepsilon=2n^{\frac{3}{2}}\|f(A)\|_F\varepsilon.
\]
For the second, relying once again on \eqref{eq6:1} and \eqref{eq6:4}, we obtain
\[
    \|\wt V\wt F'\wt V^*-\wt Vf(\wt \Sigma^2)\wt V^*\|_F = \|\wt V \wt E_3\wt V\|_F\,\dot\le\, \sqrt{n}\max_i|
    \fl(f(\sigma_i^2))
    -f(\lambda_i)|.
\]
For the third, using the bounds in \eqref{eq6:1} and \eqref{eq6:4} yields
\begin{equation}\nonumber
    \begin{split}
    \|\wt Vf(\wt \Sigma^2)\wt V^*-
    (\wt V+\wt E_2)f(\wt \Sigma^2)(\wt V + \wt E_2)^*\|_F
    & \,\dot\le\, \|\wt Vf(\wt \Sigma^2)\wt E_2^*\|_F+\|\wt E_2f(\wt \Sigma^2)\wt V^*\|_F\\
    &  \,\dot\le\, 2\|\wt V\|\|f(\wt \Sigma^2)\|\|\wt E_2\|_F\\
    & \,\dot\le\, 2\wt\gamma n\|f(A)\|\varepsilon.
    \end{split}
\end{equation}
The fourth is 0, because $\wt V+\wt E_2$ and $\wt U+\wt E_1$ are unitary, and from (jj) we have $\wt R+\Delta_2=(\wt U+\wt E_1)\wt\Sigma(\wt V+\wt E_2)$ so that we obtain
\begin{equation}\nonumber
    \begin{split}
    (\wt V+\wt E_2)f(\wt \Sigma^2)(\wt V+\wt E_2)^*
    & = f((\wt V+\wt E_2)\wt \Sigma(\wt U+\wt E_1)^*(\wt U+\wt E_1)\wt \Sigma(\wt V+\wt E_2)^*)\\
    & = f((\wt R+\Delta_2)^*(\wt R+\Delta_2)).
    \end{split}
\end{equation}
For the fifth
\begin{equation}\nonumber
    \begin{split}
    \|f((\wt R+\Delta_2)^*(\wt R+\Delta_2))-f(A)\|_F & \doteq \|f(\wt R^*\wt R+\Delta_2^*\wt R+\wt R^*\Delta_2
    )-f(A)\|_F\\
    & = \|f(A+\Delta_1+\Delta_2^*\wt R+\wt R^*\Delta_2
    )-f(A)\|_F\\
    & \doteq \|Df(A)[\Delta_1+\Delta_2^*\wt R+\wt R^*\Delta_2]\|_F\\
    & \,\dot\le\, \|Df(A)\|(n(n+1)\|A\|+2\wt q(n)\|\wt R\|\|\wt R\|)\varepsilon\\
    & \doteq \|Df(A)\|(n(n+1)+2\wt q(n))\|A\|\varepsilon\\
    &\le(n(n+1)+2\wt q(n))\cond(f; A)\|f(A)\|_F\varepsilon.
    \end{split}
\end{equation}

Summarizing, we get the bound
\begin{equation}\nonumber
\begin{split}
    &\|\wt F-f(A)\|_F\,\dot\le\,\mathcal E_1'+\mathcal E_2'+\mathcal E_3'\\
    &\mathcal E_1'=(2n^\frac{3}{2}\|f(A)\|_F+2\wt\gamma n \|f(A)\|)\varepsilon\\
    &\mathcal E_2'=(n(n+1)+2\wt q(n))\|f(A)\|_F\hbox{cond}(f;A)\varepsilon\\
    &\mathcal E_3'=\sqrt n\max_i|\hbox{fl}(f(\sigma_i^2))-f(\lambda_i)|.
\end{split}
\end{equation}

\subsection{Comparison}
In the above error analysis, we have split the error bounds into three components, namely, $\mathcal E_i$, $i=1,2,3$ for Algorithm \ref{1b} and $\mathcal E_i'$, $i=1,2,3$, for Algorithm \ref{3b}.
The first component collects the errors generated in the matrix operations, the second depends on the conditioning of the problem, and the third contains the errors generated in the point-wise computation of the function $f(x)$ or $\wh f(x)$ in  floating-point arithmetic.

Algorithms 1 and 3 show similar error bounds concerning the first component. In fact, if $\gamma$ and $\wt \gamma$ have the same magnitude, the two upper bounds 
$\mathcal E_1$ and $\mathcal E_1'$ are equivalent. 
The main difference between the two algorithms is in the second component, that is, the one related to the 
conditioning of the problem, where the coefficient is $\sqrt{n}q(n)$ for 
Algorithm \ref{1b} and $(n(n+1)+2\wt q(n))$ for Algorithm \ref{3b}. The outcome of the comparison of these two components depends on the values of $q(n)$ and $\wt q(n)$.
Observe that the third components almost coincide; in fact they differ only by the quantity $\hbox{fl}(f(\wt\lambda_i))-\hbox{fl}(f(\lambda_i))$, where $\wt\lambda_i=\hbox{fl}(\sigma_i^2)=\lambda_i(1+\delta_i)$, $|\delta_i|\le\varepsilon$.

 While the analysis does not yield a preferable algorithm and does not explain why Algorithm \ref{3b} yields better accuracy in practice, it highlights an interesting feature of the two algorithms: they are {\em mixed forward-backward stable} (if the Schur and the SVD decompositions are computed with a mixed forward-backward stable algorithm), namely, there exist a forward component $\Delta_1$ and a backward component $\Delta_2$ such that
\[
    \fl(f(A)) + \Delta_1 = f(A+\Delta_2),
\]
with $\Delta_1 = O(\varepsilon)$ and $\Delta_2 = O(\varepsilon)$.
\end{document}